\documentclass[11pt,a4paper]{article}
\usepackage[T1]{fontenc}
\usepackage[utf8]{inputenc}
\usepackage{lmodern,microtype}
\usepackage[margin=27mm]{geometry}
\usepackage{amsmath,amssymb,amsthm,mathtools}
\usepackage[dvipsnames]{xcolor}
\usepackage[colorlinks=true,linkcolor=MidnightBlue,citecolor=MidnightBlue,urlcolor=MidnightBlue]{hyperref}
\usepackage{cleveref}
\usepackage[
backend=biber,
style=alphabetic,
sorting=nyt,
doi=false,
url=false,
isbn=false
]{biblatex}
\usepackage{tikz}
\allowdisplaybreaks
\newtheorem{theorem}{Theorem}
\newtheorem{lemma}[theorem]{Lemma}
\newtheorem{corollary}[theorem]{Corollary}
\theoremstyle{remark}

\newcommand{\floor}[1]{\left\lfloor #1\right\rfloor}
\newcommand{\ceil}[1]{\left\lceil #1\right\rceil}
\newcommand{\ind}{\mathbf{1}}
\title{The planar Gates of Hell problem via recursive matrix sparsification}

\author{Bal\'azs Maga\thanks{HUN-REN Alfréd Rényi Institute of Mathematics, Reáltanoda utca 13-15, 1053 Budapest. E-mail: {\tt magab@renyi.hu}. Supported by the
NKFIH Grant no. 152535, 
funded by the Ministry of Innovation and Technology of Hungary from the National Research, Development and Innovation Fund.}}
\date{}

\begin{document}
\maketitle

\begin{abstract}
We prove that every Borel probability measure on the unit
square admits an equal-weight $n$-point approximation with
star discrepancy at most
$(\frac12\lceil\log_2 n\rceil+1)/n$.
Together with Schmidt's classical planar lower bound for
Lebesgue measure, this answers the planar Gates of Hell
problem positively.
Our proof relies on a recursive sparsification algorithm
which, for every doubly stochastic $n\times n$ matrix $A$,
produces a permutation matrix $P$ with prefix-sum error
at most $\frac12\lceil\log_2 n\rceil$, using $O(n^2)$
arithmetic operations and comparisons.

\medskip

\end{abstract}

\section{Introduction}

A classical problem in discrepancy theory is the following:
given a Borel probability measure $\mu$ on the unit hypercube
$[0,1]^d$, how well can it be approximated by equal-weight
$n$-point measures?
To make this question precise, we equip the space of Borel
probability measures on $[0,1]^d$ with the star discrepancy metric
\[
    d_*(\mu,\nu)
    = \sup_{x_1,\ldots,x_d\in[0,1]}
    \left|
        \mu\left(\prod_{i=1}^d[0,x_i]\right)
        -
        \nu\left(\prod_{i=1}^d[0,x_i]\right)
    \right|.
\]
Note that this is simply the supremum norm of the difference
of the two cumulative distribution functions. We put
\[
    D_n(\mu)=\inf_{\nu\in\mathcal{M}_n}d_*(\mu,\nu),
\]
where
\[
    \mathcal{M}_n=
    \left\{
        \frac1n\sum_{i=1}^n\delta_{p_i}:
        p_1,\ldots,p_n\in[0,1]^d
    \right\},
\]
with repetitions allowed among the points $p_i$. 

For arbitrary planar probability measures, the uniform upper bound
\[
    \sup_\mu D_n(\mu)
    =O\left(\frac{(\log n)^{3/2}}{n}\right)
\]
was established by Aistleitner, Bilyk, and Nikolov
\cite{aistleitner2018tusnady}, while for Lebesgue measure
$\lambda^2$, the better approximation rate
$D_n(\lambda^2)=\Theta(\log n/n)$ is known, with the lower bound established by Schmidt \cite{schmidt1972irregularities}, and the upper bound following from classical low-discrepancy constructions (see, e.g., \cite{halton1960efficiency}).
Whether the latter upper bound holds uniformly over all
planar probability measures is the two-dimensional case of
the \emph{Gates of Hell problem}, posed by Aistleitner,
Bilyk, and Nikolov \cite{aistleitner2018tusnady}.
In this paper, we give a positive answer:
\begin{theorem}\label{thm:main}
    For every Borel probability measure $\mu$ on the unit
    square and every positive integer $n$,
    \[
        D_n(\mu)\leq
        \frac{\frac12\lceil\log_2 n\rceil+1}{n}.
    \]
\end{theorem}

Together with Schmidt's classical lower bound
\cite{schmidt1972irregularities}, this yields
\[
    \sup_\mu D_n(\mu)
    =\Theta\left(\frac{\log n}{n}\right).
\]

The proof relies on the following steps: owing to quantile transport, it suffices to solve the problem for $\mu$ with uniform marginals, i.e., for permutons. Discretizing a permuton, we arrive at the question of how well a doubly stochastic matrix can be approximated by permutation matrices in the sense of star discrepancy, which we extend
to matrices by putting
\[
    d_*(A,B)=\max_{1\leq k,l\leq n}
    \left|\sum_{i=1}^k\sum_{j=1}^l(A_{ij}-B_{ij})\right|
\]
for any two $n\times n$ matrices $A$ and $B$. (We also refer to the double sum as a \emph{prefix-sum} of the matrix $A-B$.)
At the heart of the proof is a matrix rounding algorithm,
establishing the following discrete approximation result.

\begin{theorem}\label{thm:main2}
    For every $n\geq 1$ and every $n\times n$ doubly stochastic matrix $A$ there exists a permutation matrix $P$ with 
    $$d_*(A, P)\leq \frac{1}{2}\lceil\log_2 n\rceil.$$
    $P$ can be computed from $A$ using $O(n^2)$ arithmetic operations and comparisons.
\end{theorem}

We emphasize that unlike in classical controlled matrix rounding
(see, e.g., \cite{doerr2006unbiased}), we do not require
individual entries to be rounded to their floors or ceilings.
In particular, nonzero entries of $P$ may occur at positions
where $A$ has zero entries. This additional freedom is
essential to our discrepancy bound.

Permutons are objects of substantial interest as the limit objects of permutation sequences, in the sense of \cite{HOPPEN201393}. The subject of approximation of permutons by finite permutations was studied in \cite{maga2026approximationpermutons}, where the relationship with measure-theoretic discrepancy theory was established. In the context of permutons, the conventional metric is the rectangular metric $d_{\square}$, defined analogously to $d_*$ but including all axis-aligned rectangles in the supremum instead of only the ones anchored at the origin. By inclusion-exclusion (using one-sided limits at
the endpoints if necessary), $d_*\leq d_{\square}\leq 4d_*$. We note that \Cref{thm:main} implies the following improvement of \cite[Theorem~1.1]{maga2026approximationpermutons}:

\begin{corollary}
    For every permuton $\mu$ and $n\geq 1$, there exists a permutation $\pi$ of length $n$ such that for the naturally associated permuton $\widehat{\pi}$, being uniform over $\bigcup_{i=1}^{n}\left[\frac{i-1}{n}, \frac{i}{n}\right]\times \left[\frac{\pi(i)-1}{n},\frac{\pi(i)}{n}\right]$,
    $$d_{\square}(\mu, \widehat{\pi})=O(\log n/n).$$
\end{corollary}

\subsection{The context of our results}

Studying the asymptotics of $D_n$ is an important subject of discrepancy theory. In dimension one, we have a fairly complete understanding: quantile transport shows that
\[
    D_n(\mu)\leq D_n(\lambda)=\frac{1}{2n},
\]
with equality whenever $\mu$ is atomless
(see \cite[Section~3]{fairchild2021families}).
In higher dimensions, however, seemingly innocent questions become quite
difficult to answer.
Somewhat surprisingly, the asymptotic order of $D_n(\mu)$
is unknown even for the Lebesgue measure $\lambda^d$
when $d\geq3$.
The already mentioned classical low-discrepancy constructions yield
\[
    D_n(\lambda^d)
    =O_d\left(\frac{(\log n)^{d-1}}{n}\right)
\]
for every $d$ actually.
For a long time, the optimality of this bound was conjectured for $d\geq 3$,
a question commonly referred to as the \emph{Great Open Problem}
of discrepancy theory.

In a recent preprint, Wengiel \cite[Theorem~1.6]{wengiel2026low}
obtains the upper bound
\[
    D_n(\lambda^d)
    =O_d\left(\frac{(\log n)^{d-1-\gamma_d}}{n}\right),
\]
for $d\geq 3$ with $\gamma_d>0$. Thus, the conjectured optimality of the classical upper bound
fails in dimensions $d\geq3$, although the precise asymptotic
order remains unknown.

The Gates of Hell problem asks whether the Lebesgue measure is the worst approximable measure in order of magnitude, i.e.,
\begin{equation}\label{eq:gates-of-hell}
    \sup_\mu D_n(\mu)=O_d\bigl(D_n(\lambda^d)\bigr).
\end{equation}
This is motivated by the natural heuristic that the most evenly spread measure is the most difficult to approximate by equal-weight finitely supported measures. In \cite{aistleitner2018tusnady}, the uniform upper bound
\begin{equation}\label{eq:general-upper-bound}
    \sup_\mu D_n(\mu)
    =O_d\left(\frac{(\log n)^{d-1/2}}{n}\right),
\end{equation}
was established, where the supremum is taken over all Borel probability measures
on $[0,1]^d$.
Their proof relies on the transference principle connecting
geometric and combinatorial discrepancy.

Building on Wengiel's results, Ullrich
\cite[Theorem~1.1 and Corollary~1.2]
{ullrich2026discrepancy} recently answered the
Gates of Hell problem negatively in dimensions $d\geq3$.
More precisely, for every sufficiently large $n$, he constructs
a probability measure $\mu_n$, supported on $O_d(n\log n)$
points, such that
\[
    D_n(\mu_n)\geq
    c_d\frac{(\log n)^{d-1}}
    {n(\log\log n)^{\chi_d}}
\]
for some constants $c_d>0$ and $\chi_d>0$.
In fact, his lower bound holds even if the approximating
atomic measures are allowed to have arbitrary real weights.
Comparing this estimate with Wengiel's upper bound for
Lebesgue measure, we obtain
\[
    \frac{D_n(\mu_n)}{D_n(\lambda^d)}
    \longrightarrow\infty.
\]
Furthermore, Ullrich constructs a single countably supported
probability measure $\mu$ for which this ratio is unbounded
along a subsequence.
The case $d=2$, however, remained open until our contribution.

\subsection{Organization of the paper}
In \Cref{sec:matrix_rounding} we establish \Cref{thm:main2}. In \Cref{sec:measures} we use this to prove \Cref{thm:main}.

\section{Matrix sparsification} \label{sec:matrix_rounding}

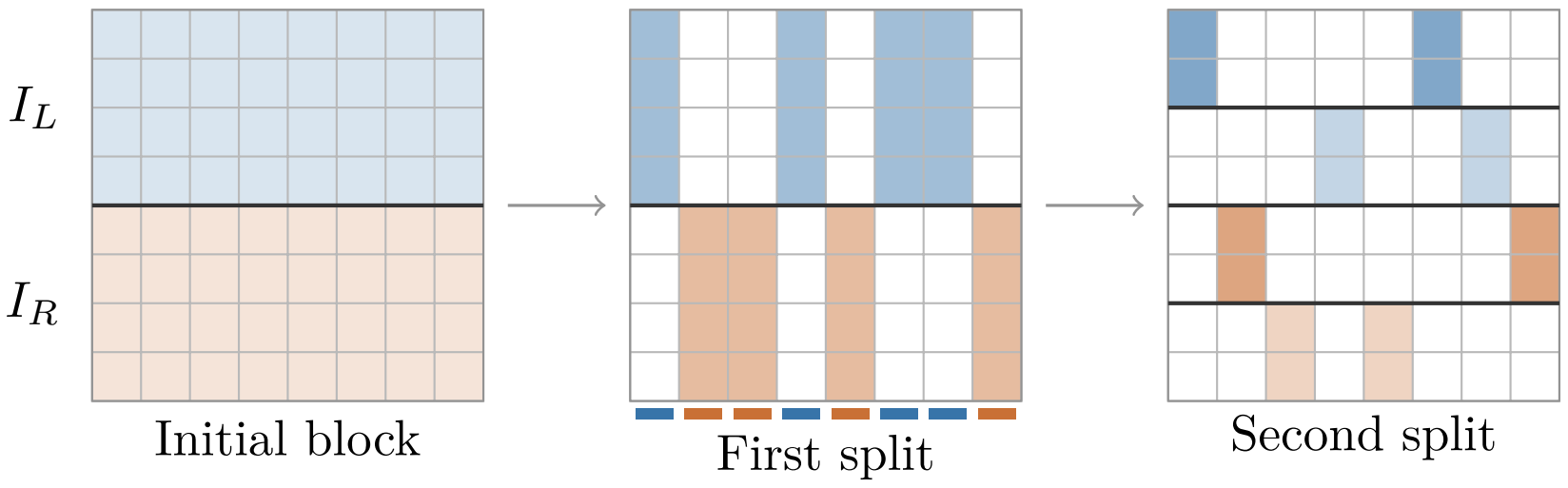
\begin{figure}[htbp]
\centering
\begin{tikzpicture}[x=0.34cm,y=0.34cm,font=\small]
\definecolor{leftblue}{RGB}{55,116,169}
\definecolor{rightorange}{RGB}{201,112,53}
\begin{scope}
 \fill[leftblue!19] (0,4) rectangle (8,8);
 \fill[rightorange!19] (0,0) rectangle (8,4);
 \draw[gray!55,step=1] (0,0) grid (8,8);
 \draw[gray!85] (0,0) rectangle (8,8);
 \draw[black!80,thick] (0,4)--(8,4);
 \node[anchor=east] at (-0.25,6) {$I_L$};
 \node[anchor=east] at (-0.25,2) {$I_R$};
 \node at (4,-0.75) {Initial block};
\end{scope}
\draw[->,semithick,gray!85] (8.5,4)--(10.5,4);
\begin{scope}[xshift=3.74cm]
 \foreach \c in {1,4,6,7}{\fill[leftblue!47] ({\c-1},4) rectangle (\c,8);}
 \foreach \c in {2,3,5,8}{\fill[rightorange!47] ({\c-1},0) rectangle (\c,4);}
 \draw[gray!55,step=1] (0,0) grid (8,8);
 \draw[gray!85] (0,0) rectangle (8,8);
 \draw[black!80,thick] (0,4)--(8,4);
 \foreach \c in {1,4,6,7}{\fill[leftblue] ({\c-0.88},-0.38) rectangle ({\c-0.12},-0.16);}
 \foreach \c in {2,3,5,8}{\fill[rightorange] ({\c-0.88},-0.38) rectangle ({\c-0.12},-0.16);}
 \node at (4,-1.15) {First split};
\end{scope}
\draw[->,semithick,gray!85] (19.5,4)--(21.5,4);
\begin{scope}[xshift=7.48cm]
 \foreach \c in {1,6}{\fill[leftblue!63] ({\c-1},6) rectangle (\c,8);}
 \foreach \c in {4,7}{\fill[leftblue!30] ({\c-1},4) rectangle (\c,6);}
 \foreach \c in {2,8}{\fill[rightorange!63] ({\c-1},2) rectangle (\c,4);}
 \foreach \c in {3,5}{\fill[rightorange!30] ({\c-1},0) rectangle (\c,2);}
 \draw[gray!55,step=1] (0,0) grid (8,8);
 \draw[gray!85] (0,0) rectangle (8,8);
 \foreach \y in {2,4,6}{\draw[black!80,thick] (0,\y)--(8,\y);}
 \node at (4,-0.75) {Second split};
\end{scope}
\end{tikzpicture}
\caption{\footnotesize{Schematic of the recursive sparsification. Coloured cells are
allowed to carry mass; white cells are forced to be zero. The actual
column assignments depend on the entries of the matrix. Note that if the initial matrix was doubly stochastic, then in each step, submatrices of a given color are also doubly stochastic, allowing for the recursion.}}
\label{fig:sparsify}
\end{figure}

Our goal in this section is to prove \Cref{thm:main2}. The idea is to sparsify $A$ recursively, preserving
its row and column sums (\Cref{fig:sparsify}). We first partition the rows into two consecutive
intervals, assign a disjoint set of columns to each interval, and move
all mass into the two resulting submatrices. We then repeat the same
procedure within each submatrix. The column sets need not be consecutive.
Each step is performed by monotone transport along the column coordinate;
this ensures that the effect on prefix sums is bounded independently of
the size of the submatrix. 

Our first lemma encapsulates the quantitative core of this procedure, showing that given a matrix $B$ and a sequence of alternative column sums we can pass from $B$ to $B'$ such that the row sums are preserved, the column sums change in the prescribed way, and the sum of entries over certain blocks (in particular, all prefix-sums) do not change too much.

\begin{lemma}\label{lem:transport}
Let $B$ be a nonnegative $p\times m$ matrix with column sums $b_1,\ldots,b_m$,
and let $b_1',\ldots,b_m'$ be nonnegative numbers satisfying
$\sum_j b_j=\sum_j b_j'$. Write
\[
 u_r:=\sum_{j=1}^r b_j,\qquad
 u_r':=\sum_{j=1}^r b_j'\qquad(0\leq r\leq m).
\]
Then there exists a nonnegative $p\times m$ matrix $B'$ with the same row
sums as $B$ and with column sums $b_1',\ldots,b_m'$ such that, for every
subset $K\subseteq\{1,\ldots,p\}$ and every $0\leq r\leq m$,
\begin{equation}\label{eq:transport}
 \sum_{i\in K}\sum_{j=1}^r(B'_{ij}-B_{ij})
 \in[\min(0,u_r'-u_r),\max(0,u_r'-u_r)].
\end{equation}

Moreover, such a matrix $B'$ can be computed using
$O(pm)$ arithmetic operations and comparisons.
\end{lemma}

\begin{proof}
Put $M=u_m=u_m'$. In the case $M=0$ we simply take $B'=B=0$.
Otherwise, for each row $i$ define $f_i$ on $(0,M]$ by
\[
 f_i(t):=\frac{B_{ij}}{b_j}\quad\text{if }u_{j-1}<t\leq u_j,
\]
where intervals of length zero are omitted. These nonnegative functions
sum to one almost everywhere, and
$B_{ij}=\int_{u_{j-1}}^{u_j} f_i(t)\,dt$.
Define
\[
 B'_{ij}:=\int_{u_{j-1}'}^{u_j'} f_i(t)\,dt.
\]
The row sums are unchanged, and the column sums are $b_j'$.
For $K\subseteq\{1,\ldots,p\}$, let $f_K:=\sum_{i\in K}f_i$.
Since $0\leq f_K\leq 1$ almost everywhere, we have
\[
 \sum_{i\in K}\sum_{j=1}^r(B'_{ij}-B_{ij})
 =\int_{u_r}^{u_r'}f_K(t)\,dt
 \in[\min(0,u_r'-u_r),\max(0,u_r'-u_r)],
\]
where the integral is oriented. This proves \eqref{eq:transport}.

To establish the complexity bound, observe that
\[
    B'_{ij}
    =
    \sum_{\substack{1\leq s\leq m\\b_s>0}}
    \frac{B_{is}}{b_s}
    \left|(u_{s-1},u_s]\cap(u'_{j-1},u'_j]\right|,
\]
where $|\cdot|$ denotes interval length.
The two partitions of $(0,M]$ into cumulative-mass intervals
have a common refinement consisting of at most $2m-1$
nonempty intervals. The positive overlap lengths can
therefore be computed in $O(m)$ operations by a simultaneous
sweep through the two ordered sequences of endpoints.
For each positive overlap, computing its contribution
to $B'$ requires $O(p)$ operations, one constant number
of operations per row. Hence the overall complexity
is $O(pm)$.

\end{proof}

Our next lemma implements a single sparsification step:

\begin{lemma}\label{lem:split}
Let $B$ be a doubly stochastic $m\times m$ matrix, and partition its rows
into $I_L$ and $I_R$, of cardinalities $\ell$ and $m-\ell$, respectively.
There exist a partition $S_L\sqcup S_R=\{1,\ldots,m\}$ of the columns,
with $|S_L|=\ell$ and $|S_R|=m-\ell$, and a doubly stochastic matrix
$B'$ such that
\[
 B'_{ij}=0\quad\text{whenever }(i,j)\in
 (I_L\times S_R)\cup(I_R\times S_L).
\]
Moreover, for every subset $K$ of the rows and every $0\leq r\leq m$,
\begin{equation}\label{eq:local}
 \left|\sum_{i\in K}\sum_{j=1}^r(B'_{ij}-B_{ij})\right|\leq\frac12.
\end{equation}
The partition and the matrix $B'$ can be
computed using $O(m^2)$ arithmetic operations and comparisons.
\end{lemma}

\begin{proof}
Let
\[
 L_r:=\sum_{i\in I_L}\sum_{j=1}^r B_{ij},\qquad
 q_r:=\floor{L_r+\tfrac12}\qquad(0\leq r\leq m).
\]
Since the column sums of $B$ are one, we have
$0\leq L_r-L_{r-1}\leq1$, and hence $q_r-q_{r-1}\in\{0,1\}$.
The row sums give $q_0=0$ and $q_m=\ell$.
Set
\[
 S_L:=\{1\leq r\leq m:q_r-q_{r-1}=1\},\qquad S_R:=\{1,\ldots,m\}\setminus S_L.
\]
Then $|S_L|=q_m-q_0=\ell$ and $|S_R|=m-\ell$. Moreover,
\begin{equation}\label{eq:round}
 \delta_r:=|S_L\cap\{1,\ldots,r\}|-L_r=q_r-L_r,
 \qquad |\delta_r|\leq\tfrac12.
\end{equation}

We now redistribute the mass of $I_L$ monotonically along the column
coordinate, so that its new column sums are $\ind_{\{j\in S_L\}}$.
This is possible by Lemma~\ref{lem:transport}, since their total is
$|I_L|$. Independently redistribute the mass of $I_R$ to obtain column
sums $\ind_{\{j\in S_R\}}$. The resulting matrix $B'$ is doubly stochastic
and has the asserted zero pattern.

Fix a column cut $r$. The change in the mass of $I_L$ up to that cut is
$\delta_r$, while the change for $I_R$ is $-\delta_r$, since the total
column sums are preserved. For an arbitrary row subset $K$, write
$K_L=K\cap I_L$ and $K_R=K\cap I_R$. Lemma~\ref{lem:transport} implies
\begin{align*}
 \sum_{i\in K_L}\sum_{j=1}^r(B'_{ij}-B_{ij})
 &\in[\min(0,\delta_r),\max(0,\delta_r)],\\
 \sum_{i\in K_R}\sum_{j=1}^r(B'_{ij}-B_{ij})
 &\in[\min(0,-\delta_r),\max(0,-\delta_r)].
\end{align*}
Adding these inclusions yields
\[
 \sum_{i\in K}\sum_{j=1}^r(B'_{ij}-B_{ij})
 \in[-|\delta_r|,|\delta_r|]\subseteq[-\tfrac12,\tfrac12],
\]
which proves \eqref{eq:local}.

Computing the cumulative sums $L_r$ requires $O(m^2)$
operations, and determining the column partition requires
$O(m)$ further operations. By \Cref{lem:transport},
the two redistributions require $O(\ell m)$ and
$O((m-\ell)m)$ operations, respectively.
Thus the entire construction requires $O(m^2)$ operations.
\end{proof}

Now we can turn to the proof of \Cref{thm:main2}.

\begin{proof}[Proof of Theorem~\ref{thm:main2}]
We construct a sequence of doubly stochastic matrices, starting with
$B^{(0)}=A$. At every stage, the rows are partitioned into consecutive
intervals. To such an interval $I$, we associate a column set
$S_I$ of cardinality $|I|$. These column sets partition the columns,
and the matrix is supported on the union of the submatrices $I\times S_I$.
Initially, there is only one block, consisting of the whole matrix.

At each stage, split every nonsingleton row interval $I$ into consecutive
intervals $I_L$ and $I_R$ whose sizes differ by at most one. Since
$B^{(k)}$ is doubly stochastic and has the prescribed support, its
restriction to $I\times S_I$ is itself a doubly stochastic matrix.
Order the columns of $S_I$ increasingly and apply Lemma~\ref{lem:split}
to this submatrix. This assigns disjoint column sets to $I_L$ and $I_R$,
and redistributes the mass accordingly. Singleton blocks are left
unchanged. Denote the resulting matrix by $B^{(k+1)}$.

We claim that
\begin{equation}\label{eq:onelevel}
 d_*(B^{(k+1)},B^{(k)})\leq\frac12.
\end{equation}
Indeed, fix a prefix rectangle $\{1,\ldots,i\}\times\{1,\ldots,j\}$.
Among the row intervals at stage $k$, all but at most one are either
entirely contained in $\{1,\ldots,i\}$ or disjoint from it. Those entirely
contained contribute zero change, because the column sums within each
parent block are preserved. The disjoint blocks contribute nothing.
If there is a partially included block $I$, the rectangle selects the
row subset $I\cap\{1,\ldots,i\}$ and a prefix of the ordered column set
$S_I$. Its change is at most $1/2$ in absolute value by
Lemma~\ref{lem:split}. This proves \eqref{eq:onelevel}.

After $h=\ceil{\log_2 n}$ stages, all row intervals are singletons and
all assigned column sets are singletons. Consequently, $B^{(h)}$ is a
permutation matrix $P$. The triangle inequality and \eqref{eq:onelevel}
give
\[
 d_*(A, P)\leq\sum_{k=0}^{h-1}
 d_*(B^{(k)}, B^{(k+1)})\leq\frac h2,
\]
as desired.

Concerning complexity, by \Cref{lem:split}, processing a block of size $m\times m$
requires $O(m^2)$ operations. At depth $k$ of the recursion,
the block sizes sum to $n$ and each is at most
$\ceil{n/2^k}$. Hence the sum of their squares is at most
$n\ceil{n/2^k}$. The overall complexity is therefore
\[
    O\left(
        n^2+\sum_{k=0}^{h-1}n\ceil{n/2^k}
    \right)
    =O(n^2),
\]
where we maintain only the active submatrices throughout
the construction.

\end{proof}

\section{From matrices to measures} \label{sec:measures}

\begin{proof}[Proof of \Cref{thm:main}]
First assume that $\mu$ is a permuton, i.e., both its marginals are uniform.
Consider the $n\times n$ doubly stochastic matrix $A$ defined by
$$A_{ij}= n\mu\left(\left[\frac{i-1}{n}, \frac{i}{n}\right] \times\left[\frac{j-1}{n}, \frac{j}{n}\right]\right) $$
Denote the collection of these grid cells by $\mathcal{Q}_n$.
By \Cref{thm:main2}, there exists a permutation matrix
$P=P_\pi$ such that
\[
    d_*(A,P)\leq \frac12\ceil{\log_2 n}.
\]
Let $\nu$ be the equal-weight empirical measure supported
on the midpoints of those cells in $\mathcal{Q}_n$ which
correspond to nonzero entries of $P$.

Observe that for any anchored rectangle
$R=[0,x]\times[0,y]$, rounding $x$ and $y$ to the nearest
integer multiples of $1/n$ (upwards in case of a tie)
yields a rectangle $R'$ containing precisely the same
supporting points of $\nu$ as $R$.
Moreover, by the uniformity of the marginals of $\mu$,
we have $|\mu(R)-\mu(R')|\leq 1/n$. Consequently,
\[
    |\mu(R)-\nu(R)|
    \leq |\mu(R)-\mu(R')|+|\mu(R')-\nu(R')|
    \leq \frac1n+\frac1n d_*(A,P).
\]
Taking the supremum over all anchored rectangles gives
\[
    d_*(\mu,\nu)
    \leq \frac{\frac12\ceil{\log_2 n}+1}{n}.
\]

Finally, we reduce the general case to the uniform-marginal
case. Let $F_1,F_2$ be the marginal distribution functions of $\mu$,
and let $(X,Y)$ have law $\mu$. With independent uniform random variables
$U_1,U_2$, also independent of $(X,Y)$, put
\begin{align*}
 X'&=F_1(X-)+U_1(F_1(X)-F_1(X-)),\\
 Y'&=F_2(Y-)+U_2(F_2(Y)-F_2(Y-)).
\end{align*}
It is well known that the law $\widetilde\mu$ of $(X',Y')$
has uniform marginals and that $Q_\#\widetilde\mu=\mu$,
where $Q=(F_1^{-1},F_2^{-1})$ is the coordinatewise
generalized inverse of the marginal distribution functions,
 \[
F_i^{-1}(u):=\inf\{x\in[0,1]:F_i(x)\geq u\}, \quad i=1,2.
\]
For any $\widetilde\nu\in\mathcal{M}_n$, put
$\nu=Q_\#\widetilde\nu\in\mathcal{M}_n$.
Since the preimage of an anchored rectangle under $Q$
is again an anchored rectangle, we have
\[
    d_*(\mu,\nu)
    =d_*(Q_\#\widetilde\mu,Q_\#\widetilde\nu)
    \leq d_*(\widetilde\mu,\widetilde\nu).
\]
Taking the infimum over $\widetilde\nu\in\mathcal{M}_n$
yields $D_n(\mu)\leq D_n(\widetilde\mu)$,
completing the proof.
\end{proof}

\subsection*{AI disclosure}
The original proof of the main result was generated using
ChatGPT (GPT-6.2) in the course of a research investigation
initiated and directed by the author. A preliminary,
AI-generated write-up was made publicly available on
Hexagon \cite{hexagon:2611.01465v1}.
The original proof was also formalized in Lean 4 using
ChatGPT. The formalization is available at \url{https://github.com/balazsmaga/planar_gates_of_hell}.

The author reformulated the argument
in terms of recursive matrix sparsification.
The present manuscript develops this reformulation and
was prepared by the author with the assistance of AI tools.

The author has independently verified every step of the
proof, understands the argument in its entirety, and takes
full responsibility for the contents of this manuscript.

\printbibliography

@article{schmidt1972irregularities,
    author  = {Schmidt, Wolfgang M.},
    title   = {Irregularities of distribution, VII},
    journal = {Acta Arithmetica},
    volume  = {21},
    pages   = {45--50},
    year    = {1972},
    doi     = {10.4064/aa-21-1-45-50}
}

@article{halton1960efficiency,
    author  = {Halton, John H.},
    title   = {On the efficiency of certain quasi-random
               sequences of points in evaluating
               multi-dimensional integrals},
    journal = {Numerische Mathematik},
    volume  = {2},
    pages   = {84--90},
    year    = {1960},
    doi     = {10.1007/BF01386213}
}

@incollection{aistleitner2018tusnady,
    author    = {Aistleitner, Christoph and
                 Bilyk, Dmitriy and
                 Nikolov, Aleksandar},
    title     = {Tusn{\'a}dy's problem, the transference
                 principle, and non-uniform {QMC} sampling},
    booktitle = {Monte Carlo and Quasi-Monte Carlo Methods:
                 MCQMC 2016},
    editor    = {Glynn, Peter W. and Owen, Art B.},
    series    = {Springer Proceedings in Mathematics
                 and Statistics},
    volume    = {241},
    pages     = {169--180},
    publisher = {Springer},
    year      = {2018},
    doi       = {10.1007/978-3-319-91436-7_8},
    eprint    = {1703.06127},
    archivePrefix = {arXiv}
}

@article{fairchild2021families,
    author  = {Fairchild, Samantha and
               Goering, Max and
               Wei{\ss}, Christian},
    title   = {Families of well approximable measures},
    journal = {Uniform Distribution Theory},
    volume  = {16},
    number  = {1},
    pages   = {53--70},
    year    = {2021},
    doi     = {10.2478/udt-2021-0003}
}

@article{wengiel2026low,
    author  = {Wengiel, Nicola},
    title   = {Low Moments, Small Balls and Star Discrepancy},
    journal = {arXiv preprint arXiv:2611.24934},
    year    = {2026},
    eprint  = {2611.24934},
    archivePrefix = {arXiv},
    primaryClass  = {math.CA}
}

@article{ullrich2026discrepancy,
    author  = {Ullrich, Mario},
    title   = {Discrepancy and numerical integration
               for the worst measure},
    journal = {arXiv preprint arXiv:2611.37951},
    year    = {2026},
    eprint  = {2611.37951},
    archivePrefix = {arXiv},
    primaryClass  = {math.NA}
}

@article{HOPPEN201393,
  title = {Limits of permutation sequences},
  journal = {Journal of Combinatorial Theory, Series B},
  volume = {103},
  number = {1},
  pages = {93-113},
  year = {2013},
  issn = {0095-8956},
  doi = {https://doi.org/10.1016/j.jctb.2012.09.003},
  url = {https://www.sciencedirect.com/science/article/pii/S0095895612000706},
  author = {Carlos Hoppen and Yoshiharu Kohayakawa and Carlos Gustavo Moreira and Balázs Ráth and Rudini {Menezes Sampaio}},
}

@misc{maga2026approximationpermutons,
      title={On the approximation of permutons}, 
      author={Balázs Maga},
      year={2026},
      eprint={2605.02298},
      archivePrefix={arXiv},
      primaryClass={math.CO},
      url={https://arxiv.org/abs/2605.02298}, 
}

@misc{hexagon:2611.01465v1,
  title={The planar Gates of Hell problem: an optimal-order discrepancy bound for arbitrary probability measures},
  key={hexagon:2611.01465v1},
  howpublished={Hexagon preprint hexagon:2611.01465v1},
  year={2026},
  note={Contributors: Balázs Maga},
  url={https://hexagonmath.org/2611.01465v1}
}

@inproceedings{doerr2006unbiased,
    author    = {Doerr, Benjamin and Friedrich, Tobias
                 and Klein, Christian and Osbild, Ralf},
    title     = {Unbiased Matrix Rounding},
    booktitle = {Algorithm Theory -- SWAT 2006},
    series    = {Lecture Notes in Computer Science},
    volume    = {4059},
    pages     = {102--112},
    publisher = {Springer},
    year      = {2006},
    eprint    = {cs/0604068},
    archivePrefix = {arXiv}
}

\end{document}